\documentclass[12pt]{amsart}
\usepackage{amsmath}
\usepackage{amssymb}
\usepackage{amsfonts}
\usepackage{amsthm}\usepackage{mathrsfs}
\usepackage{comment}
\usepackage[normalem]{ulem}
\usepackage{enumerate}

\usepackage{geometry}
\usepackage{mathtools}
\mathtoolsset{showonlyrefs}
\usepackage{hyperref}
\hypersetup{colorlinks=true,
linktoc=all,linkcolor=black,
citecolor=black}
\usepackage{tikz}
\usepackage{bbm}
\usepackage{mathptmx}

\newcommand{\bea}{\begin{eqnarray}}
\newcommand{\eea}{\end{eqnarray}}

\newcommand{\D}{\mathbb{D}}

\def\textmatrix#1&#2\\#3&#4\\{\bigl({#1 \atop #3}\ {#2 \atop #4}\bigr)}
\def\dispmatrix#1&#2\\#3&#4\\{\left({#1 \atop #3}\ {#2 \atop #4}\right)}
\newcommand{\be}{\begin{equation}}
\newcommand{\ee}{\end{equation}}
\newcommand{\ben}{\begin{eqnarray*}}
\newcommand{\een}{\end{eqnarray*}}

\newcommand{\bi}{\begin{itemize}}
\newcommand{\ei}{\end{itemize}}

\newcommand{\imag}{\mathrm{i}}
\newcommand{\e}{\mathrm{e}}

\newcommand{\C}{\mathbb{C}}
\newcommand{\R}{\mathbb{R}}

\newcommand{\diff}{\mathrm{d}}

\newcommand{\Ordo}{\mathrm{O}}
\newcommand{\HB}[1]{\mathscr{H}^\infty_{\mathbb{B},#1}}

\newcommand{\dA}{\mathrm{dA}}

\theoremstyle{definition}

\theoremstyle{plain}

\newtheorem{thm}{Theorem}[subsection]

\newtheorem{lem}[thm]{Lemma}

\theoremstyle{definition}

\numberwithin{equation}{subsection}
\numberwithin{figure}{section}
\title{Addendum to ``Soft Riemann--Hilbert problems and planar orthogonal polynomials''}
\author{Haakan Hedenmalm}
\date{14 December 2026}
\begin{document}
\lefthyphenmin=2\relax
\righthyphenmin=3\relax
\begin{abstract}
For planar orthogonal polynomials of degree $m$ with weight $\e^{-2mQ}$, we improve the relative error bound in the strong asymptotics from $\Ordo(\e^{-c\sqrt m})$ to $\Ordo(\e^{-\delta m})$, with $c,\delta>0$. The loss in the earlier estimate arose from the geometry of the polarization cells used in the soft Riemann--Hilbert recursion. By reshaping the cells, we eliminate the loss of analytic radius in the division step. This reduces the Gevrey order from two to one and gives exponential accuracy across the droplet boundary under the same regularity assumptions. In particular, for all sufficiently large $m$, the zeros of the orthogonal polynomial lie inside the droplet and stay a fixed positive distance from its boundary.
\end{abstract}
\maketitle
\section{Introduction}
\subsection{The problem}\label{assumptions}
For planar orthogonal polynomials of degree $m$, we improve the relative error bound of Theorem~1.2 in~\cite{SoftRH} from $\Ordo(\e^{-c\sqrt m})$ to $\Ordo(\e^{-\delta m})$. Aron Wennman suggested this improvement by analogy with the Bergman kernel expansion for real-analytic weights.

The geometry of the cells from Section~5 in~\cite{SoftRH} accounts for the square root in the exponent. On these neighborhoods of $\{(z,z):|z|=1\}$ we estimate polarized functions in the supremum norm. Each step required two successive reductions of the cell, one for differentiation and one for division by $1-z\bar w$. We choose new cells on which exterior harmonic extension and the divided difference are bounded without loss of radius. Only differentiation now requires a smaller cell. The bound for the $k$th iterate improves from $C_1^k k^{2k}$ to $C_2^k k^k$, so truncation at an index proportional to $m$ gives an exponentially small error.

Let $Q:\C\to\R$ be \emph{$1$-admissible}, that is, $Q\in C^2(\C)$ and
$\liminf_{|z|\to\infty} Q(z)/\log |z|>1$. We write
$\dA(z):=\pi^{-1}\diff x\,\diff y$ for normalized area measure, where $z=x+\imag y$, and put
\[
 \langle f,g\rangle_{mQ}:=\int_{\C}f\,\overline{g}\,\e^{-2mQ}\,\dA,
 \qquad \|f\|_{mQ}^2:=\langle f,f\rangle_{mQ}.
\]
For $m$ sufficiently large and $n/m$ close to $1$, let $P_{m,n}$ denote the monic orthogonal polynomial of degree $n$ for this inner product. We first take $n=m$ and write $P:=P_{m,m}$. Thus
\[
 P(z)=z^m+\cdots,\qquad
 \langle P,z^j\rangle_{mQ}=0,\quad j=0,\ldots,m-1.
\]

For $\tau$ near $1$, let $\check Q_\tau$ be the largest subharmonic minorant of $Q$ with growth $\tau\log|z|+\Ordo(1)$ at infinity. We write $\mathscr{S}_\tau:=\operatorname{supp}\Delta\check Q_\tau$ for the droplet and $\Gamma_\tau:=\partial\mathscr{S}_\tau$ for its boundary. We assume that $\mathscr{S}_1$ is simply connected, with real-analytic Jordan boundary, and coincides with the contact set $\{\check Q_1=Q\}$. We require $Q$ to be real-analytic and strictly subharmonic near $\Gamma_1$.

\subsection{Main result}\label{main-result}
The soft Riemann--Hilbert recursion of \cite{SoftRH} approximates $P$ with exponential accuracy up to and across $\Gamma_1$. For $r>0$, put $\D_\e(0,r):=\{z\in\C:|z|>r\}$.

Let $\phi$ map $\C\setminus\mathscr{S}_1$ conformally onto the exterior disk $\D_\e(0,1)$, with $\phi(\infty)=\infty$ and $\phi'(\infty):=\lim_{z\to\infty}\phi(z)/z>0$. Let $\mathscr{Q}$ be the bounded holomorphic function on $\C\setminus\mathscr{S}_1$ with $\operatorname{Re}\mathscr{Q}=Q$ on $\Gamma_1$ and $\operatorname{Im}\mathscr{Q}(\infty)=0$. Both functions extend holomorphically across $\Gamma_1$. The harmonic continuation of $\check Q_1$ from the exterior is then $\breve Q_1=\operatorname{Re}\mathscr{Q}+\log|\phi|$.

Following Subsection~3.1 in~\cite{SoftRH}, we use upright letters for the transformed functions in the disk coordinate $\zeta=\phi(z)$. The recursion gives holomorphic functions $\mathrm{F}_j$, independent of $m$, on a common neighborhood of the closed exterior disk, including infinity. We write
\[
 \mathrm{F}^{\approx}(\zeta):=\sum_{j=0}^{N}m^{-j}\mathrm{F}_j(\zeta)
\]
for the expansion truncated at order $N$. The leading term $\mathrm{F}_0$ has no zeros there. As we recall in Subsection~\ref{reconstruction}, the coefficients are normalized by
\[
 \mathrm{F}_0(\infty)=1,\qquad \mathrm{F}_j(\infty)=0\quad (j\geq1).
\]
Returning to the $z$-plane, we put
\[
 F^{\approx}:=\phi'(\mathrm{F}^{\approx}\circ\phi),\qquad
 P^{\approx}:=c_m\,\phi^m\e^{m\mathscr{Q}}F^{\approx},
 \qquad c_m:=\big(\phi'(\infty)\big)^{-m-1}\e^{-m\mathscr{Q}(\infty)}>0.
\]
Both $\phi(z)/z$ and $\phi'(z)$ tend to $\phi'(\infty)$ as $z\to\infty$. Since $\mathrm{F}^{\approx}(\infty)=1$ for every $N$, this choice of $c_m$ gives $P^{\approx}(z)/z^m\to1$, in agreement with the monic normalization of $P$.

\begin{thm}\label{main}
Under the above assumptions, one can choose $N\asymp m$, a constant $\delta>0$ and a fixed smooth cutoff $\chi$ such that
\begin{equation}\label{norm}
 \|P-\chi P^{\approx}\|_{mQ}=\Ordo(c_m \e^{-\delta m}),\qquad
 \|P\|_{mQ}\sim\|\chi P^{\approx}\|_{mQ}\asymp c_m m^{-1/4}.
\end{equation}
Here $\chi$ equals one on a fixed neighborhood $V$ of the closed exterior of $\mathscr{S}_1$ (including infinity) and vanishes outside a slightly larger neighborhood on which $P^{\approx}$ is defined. On $V$, after possibly reducing $\delta$, we have
\begin{equation}\label{uniform}
 P=c_m\phi^m \e^{m\mathscr{Q}}\phi^{\prime}
 \left(\mathrm{F}^{\approx}\circ\phi+\Ordo(\e^{-\delta m})\right).
\end{equation}
In particular, the zeros of $P$ stay a fixed positive distance from $\Gamma_1$ for all sufficiently large $m$.
\end{thm}
The proof combines the global estimates of \cite{SoftRH} with a sharper bound on the growth of the iterates in the recursion.
\section{A supremum-norm scale}
\subsection{The geometry of polarization}
We retain the polarization $f^\diamond(z,w)$ from Subsection~5.2 in~\cite{SoftRH}, holomorphic in $(z,\bar w)$, with $f^\diamond(z,z)=f(z)$. For $\sigma>0$, the original cells were
\[
 \widehat{\mathbb A}_\sigma=\{(z,w):\rho_\sigma<|z|,|w|<\rho_\sigma^{-1},\ |z-w|<2\sigma\},
 \qquad \rho_\sigma:=\sqrt{1+\sigma^2}-\sigma.
\]
Straightening the divisor in the coordinates $(z,u)$, where $u:=z\bar w-1$, presents a difficulty. For $k>0$, the polarized exterior harmonic extension of $z^k$ is $\bar w^{-k}=z^k(1+u)^{-k}$. The absolute Taylor sum of $(1+u)^{-k}$ at radius $1-\e^{-\sigma}$ is $\e^{k\sigma}$. We thus use the symmetric cells
\[
 \widehat{\mathbb B}_\sigma:=\{(z,w): |z|,|w|>\e^{-\sigma},\ |1-z\bar w|<1-\e^{-\sigma}\}.
\]
The diagonal restriction is the annulus
\[
 \mathbb B_\sigma=\{z:\e^{-\sigma/2}<|z|<\sqrt{2-\e^{-\sigma}}\}.
\]
We write $\HB{\sigma}:=H^\infty(\widehat{\mathbb B}_\sigma)$ for the Banach algebra of bounded functions holomorphic in $(z,\bar w)$, with the supremum norm $\|\cdot\|_{\mathbb B,\sigma}$. Subsection~5.2 in~\cite{SoftRH} uses the spaces $\mathscr{H}^\infty_\sigma$ on $\widehat{\mathbb A}_\sigma$. The index $\mathbb B$ distinguishes the two scales. We suppress the diamond on polarized functions. Restrictions are contractive and polarized conjugation $f(z,w)\mapsto\bar f(w,z)$ is isometric.
\begin{lem}\label{containment}
There are absolute constants $0<c<1<C$ such that, for all sufficiently small $\sigma>0$,
\[
 \widehat{\mathbb A}_{c\sigma}\subset\widehat{\mathbb B}_\sigma
 \subset\widehat{\mathbb A}_{C\sigma}.
\]
\end{lem}
\begin{proof}
On $\widehat{\mathbb B}_\sigma$ both moduli lie between $\e^{-\sigma}$ and $2\e^\sigma-1$. Also
\[
 |z-w|\leq (|z\bar w-1|+|1-|w|^2|)/|w|=\Ordo(\sigma).
\]
Since $\rho_t=1-t+\Ordo(t^2)$, this proves the second inclusion for sufficiently large fixed $C$. Conversely on $\widehat{\mathbb A}_t$ both moduli are $1+\Ordo(t)$, and
\[
 |1-z\bar w|\leq |1-|w|^2|+|z-w||w|=\Ordo(t).
\]
Taking $t=c\sigma$ with sufficiently small fixed $c$ proves the first inclusion, using $1-\e^{-\sigma}=\sigma+\Ordo(\sigma^2)$. All constants are independent of the potential.
\end{proof}
Thus the two scales describe the same analytic germs. In particular, the fixed multipliers of \cite{SoftRH} belong to the new scale after reducing its parameter. The symmetry of the new cells allows us to hold fixed whichever of the two coordinates has smaller modulus. Near the divisor we can then take a transverse disk whose boundary stays away from the divisor, even though the divisor meets the boundary of the cell.
\subsection{Harmonic extension and Laurent projections}
We use Laurent series on $\mathbb T$ to estimate harmonic extension to $\D_\e:=\D_\e(0,1)$. Following Subsection~2.3 in~\cite{SoftRH}, we write $\mathbf{P}_{H^2_-}$ and $\mathbf{P}_{H^2_{-,0}}$ for the exterior Szeg\H{o} projections onto the modes $k\leq0$ and $k<0$, respectively.
\begin{lem}\label{harmonic}
The exterior harmonic extension operator $\mathbf{U}_{\D_\e}$ is bounded on $\HB{\sigma}$ with norm at most $1+2/(1-\e^{-\sigma})$. Both exterior Szeg\H{o} projections, applied to the trace on $\mathbb T$, map $\HB{\sigma}$ boundedly into $H^\infty(\D_\e(0,\e^{-\sigma}))$, with bounds depending only on $\sigma$.
\end{lem}
\begin{proof}
Put $K:=\|f\|_{\mathbb B,\sigma}$ and write $g(z):=f(z,1/\bar z)=\sum_{k\in\mathbb Z}a_kz^k$ on $\e^{-\sigma}<|z|<\e^\sigma$. Cauchy's estimates give $|a_k|\le K\e^{-\sigma|k|}$. Split $g=g_++g_-$ according to $k\geq0$ and $k<0$. For $1\le |z|<\e^\sigma$ we obtain $|g_-|\le K/(\e^\sigma-1)$ and hence $|g_+|\le K/(1-\e^{-\sigma})$. By the maximum principle the latter bound holds throughout $|z|<\e^\sigma$. On the annulus we thus have $|g_-|\le K+K/(1-\e^{-\sigma})$. Since $g_-(\infty)=0$, this bound extends to $\D_\e(0,\e^{-\sigma})$.
As $1/\bar w$ and $z$ lie in the respective disks, the formula $\mathbf{U}_{\D_\e}[f](z,w)=g_+(1/\bar w)+g_-(z)$ gives the asserted bound. The projection bounds follow from $\mathbf{P}_{H^2_-}[f]=a_0+g_-$ and $\mathbf{P}_{H^2_{-,0}}[f]=g_-$.
\end{proof}
\subsection{Division without loss of radius}
Since $f$ and $\mathbf{U}_{\D_\e}[f]$ agree on $\mathbb T$, analytic continuation shows that $f-\mathbf{U}_{\D_\e}[f]$ vanishes on the entire divisor $z\bar w=1$.
\begin{lem}\label{division}
If $G\in \HB{\sigma}$ vanishes on $z\bar w=1$, then
\[
 \left\|\frac{G}{z\bar w-1}\right\|_{\mathbb B,\sigma}\le \frac{4}{1-\e^{-\sigma}}\|G\|_{\mathbb B,\sigma}.
\]
\end{lem}
\begin{proof}
Recall the notation $u=z\bar w-1$ and put $d:=(1-\e^{-\sigma})/4$. For $|u|\ge d$ the estimate is immediate. For $|u|<d$ we have $\min(|z|,|w|)<\sqrt{1+d}$. Suppose first that $z$ is the coordinate whose modulus is smaller. If the moduli are equal, either choice will do. Hold $z$ fixed and put $H(\zeta):=G\bigl(z,(1+\bar\zeta)/\bar z\bigr)$ for $|\zeta|\le d$. By assumption $|u|<d$, so $u$ lies in this disk. Also,
\[
 \left|\frac{1+\bar\zeta}{\bar z}\right|\ge\frac{1-d}{\sqrt{1+d}}>1-2d>1-4d=\e^{-\sigma}.
\]
Thus $H$ is well defined and holomorphic in $\zeta$, since $G$ is holomorphic in $\bar w$ and $\bar w=(1+\zeta)/z$. As $H(0)=0$, the maximum principle for $H(\zeta)/\zeta$ gives the bound at $\zeta=u$. If $|w|<|z|$, just interchange $z$ and $w$. By local division, the quotient is holomorphic across the divisor.
\end{proof}
The freedom to vary the transverse direction gives a bounded divided difference operator
\begin{equation}\label{divided-difference}
 \mathbf{M}\colon\HB{\sigma}\to\HB{\sigma},\qquad
 \mathbf{M}[f](z,w):=\frac{f(z,w)-\mathbf{U}_{\D_\e}[f](z,w)}{1-z\bar w}.
\end{equation}
\subsection{Differentiation}
On a compact scale interval $0<\sigma_-\le\sigma'<\sigma\le\sigma_+$, both coordinates have modulus less than $2\e^{\sigma_+}$. The margins in the defining inequalities are at least $\e^{-\sigma_+}(\sigma-\sigma')$. Holding $z$ fixed, a $\bar w$-disk of radius $c(\sigma-\sigma')$, with $c=\e^{-\sigma_+}/(4\e^{\sigma_+})$, stays in $\widehat{\mathbb B}_\sigma$ at every point of $\widehat{\mathbb B}_{\sigma'}$. Cauchy's estimate gives
\begin{equation}\label{diff}
 \|\partial_{\bar w} f\|_{\mathbb B,\sigma'}\le\frac{C}{\sigma-\sigma'}\|f\|_{\mathbb B,\sigma}.
\end{equation}
Only differentiation costs a reduction in the width parameter $\sigma$.
\section{The soft Riemann--Hilbert recursion}
\subsection{Identification of the operators}
For the functions $A$ and $B$ in the soft Riemann--Hilbert problem, we put $\mathrm{A}:=A\circ\phi^{-1}$ and $\mathrm{B}:=B\circ\phi^{-1}$. Equations~(3.2.2) and (5.2.2) in~\cite{SoftRH} give the recursion $\mathrm{B}=\mathrm{B}_0+m^{-1}\mathbf T[\mathrm{B}]$. With $\mathbf{M}$ as in~\eqref{divided-difference}, we have
\begin{equation}\label{operators}
 \mathbf T[f]=\mathbf L[(\overline{\mathrm{H}}_{\mathrm{R}})^{-1}\bar\partial f],\qquad
 \mathbf L[g]=\frac{(1-|z|^2)\overline{\mathrm{H}}_{\mathrm{R}}}{4\widehat{\mathrm{R}}\,\bar\partial\widehat{\mathrm{R}}}\,\mathbf M[g]
 -\frac{W_{\mathrm{R}}}{\sqrt{2\pi}\,z\mathrm{H}_{\mathrm{R}}}\,\mathbf{P}_{H^2_-}[g].
\end{equation}
Here $R:=Q-\breve Q_1$ and $\mathrm{R}:=R\circ\phi^{-1}$. The signed square root $\widehat{\mathrm{R}}$ of $\mathrm{R}$ near $\mathbb T$ is positive outside and negative inside. We take the functions $\mathrm{H}_{\mathrm{R}},W_{\mathrm{R}},\mathrm{B}_0$ from Section~3 in~\cite{SoftRH}. In particular, $\mathrm{H}_{\mathrm{R}}$ is holomorphic and zero-free on the closed exterior disk, with $\mathrm{H}_{\mathrm{R}}(\infty)>0$ and $|\mathrm{H}_{\mathrm{R}}|^4=\pi^{-1}\Delta\mathrm{R}$ on $\mathbb T$, where $\Delta:=\partial\bar\partial$. The coefficient of $\mathbf M[g]$ extends real-analytically across $\mathbb T$ since $\widehat{\mathrm{R}}$ has a simple transverse zero there and $\bar\partial\widehat{\mathrm{R}}\ne0$. By Subsection~5.2 in~\cite{SoftRH}, the three multipliers in~\eqref{operators} and $\mathrm{B}_0$ are real-analytic near $\mathbb T$ and admit polarizations on a common neighborhood.
\subsection{The improved growth estimate}
Choose $0<\sigma_-<\sigma_+$ sufficiently small that all fixed multipliers are bounded on $\widehat{\mathbb B}_{\sigma_+}$. For $0\leq t\leq1$ we reparametrize the scale by setting
\[
 \sigma(t):=\sigma_-+t(\sigma_+-\sigma_-),\qquad
 \mathscr{X}_t:=\HB{\sigma(t)}.
\]
Lemmas \ref{harmonic} and \ref{division} hold uniformly in $t$. Since $z\in\D_\e(0,\e^{-\sigma(t)})$ on $\widehat{\mathbb B}_{\sigma(t)}$, $\mathbf{P}_{H^2_-}$ is bounded on $\mathscr{X}_t$. The multiplier bounds and \eqref{diff} give
\begin{equation}\label{loss}
 \|\mathbf T[f]\|_{\mathscr{X}_v}\leq \frac{C}{t-v}\|f\|_{\mathscr{X}_t},\qquad 0\leq v<t\leq1.
\end{equation}
\begin{thm}\label{growth}
For fixed $0<v<t\leq1$ there is $M>0$ such that, for all integers $n\geq1$,
\[
 \|\mathbf T^n[f]\|_{\mathscr{X}_v}\leq M^n n^n\|f\|_{\mathscr{X}_t}.
\]
In particular the iterates are of Gevrey order one.
\end{thm}
\begin{proof}
Applying \eqref{loss} in $n$ equal steps from $t$ to $v$ gives $M=C/(t-v)$. The factorial version follows from the estimate $n^n\leq \e^n n!$, a trivial consequence of Stirling's formula.
\end{proof}
\subsection{Truncation and reconstruction}\label{reconstruction}
Fix $v=1/2,t=1$ in Theorem \ref{growth}, enlarging $M$ if needed. Write $\mathrm{B}_j:=\mathbf T^j[\mathrm{B}_0]$ for $j\geq1$ and put $N:=\lfloor m/(\e M)\rfloor$. For sufficiently large $m$, set
\[
 \mathrm{B}^{\approx}:=\sum_{j=0}^{N-1}m^{-j}\mathrm{B}_j,
 \qquad \mathscr{E}_m:=\mathrm{B}^{\approx}-\mathrm{B}_0-m^{-1}\mathbf T[\mathrm{B}^{\approx}].
\]
By telescoping, $\mathscr{E}_m=-m^{-N}\mathrm{B}_N$, so that $\|\mathscr{E}_m\|_{\mathscr{X}_{1/2}}\leq \e^{-N}\|\mathrm{B}_0\|_{\mathscr{X}_1}$. Moreover, $\|\mathrm{B}^{\approx}\|_{\mathscr{X}_{1/2}}=\Ordo(1)$ by summation, and \eqref{diff} gives $\|\bar\partial \mathrm{B}^{\approx}\|_{\mathscr{X}_{1/4}}=\Ordo(1)$.

Formulas (3.3.2) and (3.3.3) of \cite{SoftRH} recover $\mathrm{A}\!^{\approx}$ and $\mathrm{F}^{\approx}$ from $\mathrm{B}^{\approx}$ using $\mathbf{P}_{H^2_-}$ and $\mathbf{P}_{H^2_{-,0}}$, respectively. Inserting the sum for $\mathrm{B}^{\approx}$ in (3.3.3) gives
\[
 \mathrm{F}_0:=a_1\mathrm{H}_{\mathrm{R}},\qquad
 \mathrm{F}_j:=\frac{\mathrm{H}_{\mathrm{R}}}{\sqrt{2\pi}}\,\mathbf{P}_{H^2_{-,0}}\!\left[\frac{\partial\bar{\mathrm{B}}_{j-1}}{\mathrm{H}_{\mathrm{R}}}\right],
 \quad j\geq1,
\]
where $a_1:=1/\mathrm{H}_{\mathrm{R}}(\infty)$. The factor $m^{-1}$ in (3.3.3) raises the truncation index to $N$. Since $\mathbf{P}_{H^2_{-,0}}$ omits the constant term, $\mathrm{F}_j(\infty)=0$ for $j\geq1$, as in Subsection~\ref{main-result}.

On the smaller exterior disk $\D_\e(0,\e^{-\sigma_-})$, Lemma~\ref{harmonic} bounds both projections. For small $\sigma_-$, the bounds of Subsection~5.9 in~\cite{SoftRH} apply to the exterior factors there. Hence
\[
 \mathrm{A}\!^{\approx}=\frac{a_1}{z\mathrm{H}_{\mathrm{R}}}+\Ordo(m^{-1}),\qquad
 \mathrm{F}^{\approx}=a_1\mathrm{H}_{\mathrm{R}}+\Ordo(m^{-1})
\]
uniformly on the closed exterior with a fixed inward collar. In particular $\mathrm{F}^{\approx}$ is bounded away from zero there, since $\mathrm{H}_{\mathrm{R}}$ is nonvanishing, including at infinity.
\subsection{Uniformity and Gevrey remainders}\label{remainders}
\enlargethispage{\baselineskip}
We follow Subsections~5.8 and 5.9 in~\cite{SoftRH}. At each of the $j-1$ steps along the scale $\sigma(t)$ from $t=1$ to $t=1/2$ we apply Lemma~\ref{harmonic}. With $C$ as in~\eqref{loss}, Theorem~\ref{growth} gives
\[
 \|\mathrm{B}_{j-1}\|_{\mathscr X_{1/2}}
 \leq (2\e C)^{j-1}(j-1)!\,\|\mathrm{B}_0\|_{\mathscr X_1},\qquad j\geq1.
\]

In this subsection, $\|\cdot\|_\infty$ denotes the $H^\infty$ norm on the exterior disk $\D_\e(0,\e^{-\sigma(0)})$. By~\eqref{diff}, differentiation takes us to $\mathscr X_{1/4}$. Applying Lemma~\ref{harmonic} again gives $\|\mathrm{F}_j\|_\infty\leq K\|\mathrm{B}_{j-1}\|_{\mathscr X_{1/2}}$, with $K$ independent of $j$ and $m$. For $D:=\max\{2\e C,K,\|\mathrm{B}_0\|_{\mathscr X_1}\}$ we obtain $\|\mathrm{F}_j\|_\infty\leq D^{j+1}j!$.

Enlarge $M$ in Subsection~\ref{reconstruction} so that $M\geq 2D/\e$ and hence $DN/m\leq D/(\e M)\leq1/2$, where we recall that $N$ was chosen so that $N=\lfloor m/(\e M)\rfloor$. Summing a geometric majorant gives
\[
 \text{\small$\textstyle\left\|\mathrm{F}^{\approx}-\sum_{j=0}^{k-1}m^{-j}\mathrm{F}_j\right\|_\infty$}
 \leq 2D^{k+1}k!\,m^{-k},\qquad 1\leq k\leq N.
\]
For a fixed scale $\sigma(t)$, uniform bounds in $\mathscr X_1$ for $\mathrm{B}_0$ and the three multipliers in~\eqref{operators} and on the exterior disk for $\mathrm{H}_{\mathrm{R}}$ and $1/\mathrm{H}_{\mathrm{R}}$ give a common choice of $D$ and $M$.
\section{Passage to the orthogonal polynomial}
\subsection{Weighted norm}
We spell out the dependence on the residual in the global argument. Choose the fixed cutoffs from Section~4 in~\cite{SoftRH} within the collar just constructed. This is possible since the diagonal slice of $\widehat{\mathbb B}_\sigma$ is the annulus $\e^{-\sigma/2}<|z|<\sqrt{2-\e^{-\sigma}}$. The cutoff transition lies strictly inside the circle, where $\mathrm{R}$ has a positive minimum. Equations~(4.4.3) and (4.4.4) in~\cite{SoftRH} give a monic polynomial $P^*$ with
\[
 \|P^*-\chi P^{\approx}\|_{mQ}=\Ordo(c_m m^{-1}\e^{-c_0m}),
\]
\[
 \operatorname{dist}(P^*,(\mathrm{Pol}_{m-1})^\perp)
 \leq Cc_m\left(m^{1/2}\e^{-c_0m}+m^{1/2}\|\mathscr{E}_m\|_{\infty}\right).
\]
Here $c_0>0$ may decrease when the cutoffs are moved. The boundedness of $\mathrm{A}\!^{\approx},\mathrm{B}^{\approx},\mathrm{F}^{\approx}$ allows us to absorb the other factors in (4.4.4). We already arranged in Subsection~\ref{reconstruction} that $\|\mathscr{E}_m\|_{\mathscr X_{1/2}}\leq \e^{-N}\|\mathrm{B}_0\|_{\mathscr X_1}$. Restricting to the diagonal, we obtain $\|\mathscr{E}_m\|_\infty=\Ordo(\e^{-N})$ on the fixed annulus in (4.4.4). Since $N\asymp m$, the distance is $\Ordo(c_m \e^{-c_1m})$ for some $c_1>0$. The projection onto the orthogonal complement is a scalar multiple $\lambda P$, since $P^*$ has degree $m$. The Bernstein--Walsh estimate (4.3.7), followed by comparison of leading coefficients at infinity as in (4.4.6), gives $|1-\lambda|=\Ordo(\e^{-c_2m})$ (polynomial factors are absorbed by reducing $c_2$). The norm identity (4.3.6) and the uniform leading term of $\mathrm{F}^{\approx}$ give $\|\chi P^{\approx}\|_{mQ}\asymp c_m m^{-1/4}$, as in (4.4.7). The triangle inequality now gives both assertions in \eqref{norm}.
\subsection{A fixed collar}
\enlargethispage{\baselineskip}
The pointwise estimate (4.4.9) of \cite{SoftRH}, applied with the improved norm bound, gives
\[
 |P-P^{\approx}|\leq Cc_m \e^{-c_3m}\e^{m\check Q_1}
\]
on a fixed smaller exterior neighborhood where the cutoff is identically one, with polynomial factors absorbed in $c_3>0$. On dividing by $c_m\phi^m \e^{m\mathscr{Q}}\phi^{\prime}$, the extra exponential factor in the modulus is $\e^{m(\check Q_1-\breve Q_1)}$. This factor is one in the exterior, and its exponent is $\Ordo(\operatorname{dist}(z,\Gamma_1)^2)$ on the inward side. We then choose a fixed smaller collar on which $\check Q_1-\breve Q_1\le c_3/2$, from which the asymptotics~\eqref{uniform} follows. The nonvanishing of the leading term of $\mathrm{F}^{\approx}$ gives the zero-free assertion of Theorem \ref{main}.
\section{Uniformity for degrees near the weight parameter}
\subsection{Regular evolution and common analytic neighborhoods}
We retain the assumptions of Subsection~\ref{assumptions}. For the local evolution of the boundary, real analyticity and strict subharmonicity of $Q$ are needed only near $\Gamma_1$.

\begin{lem}\label{evolution}
For some $\epsilon>0$ and all $\tau\in I:=[1-\epsilon,1+\epsilon]$, the droplet $\mathscr S_\tau$ is simply connected and coincides with the contact set $\{\check Q_\tau=Q\}$. Let $\phi_\tau$ be the normalized exterior map for $\mathscr S_\tau$. The inverse maps $\phi_\tau^{-1}$ extend univalently to a common exterior disk $\D_\e(0,r_0)$, $0<r_0<1$, and depend real-analytically on $\tau$ there.
\end{lem}
\begin{proof}
Evolve the exterior of $K_1:=\mathscr S_1$ by Hele--Shaw flow with weight $2\Delta Q$, injection at infinity and backward time $\tau$. The proof of Theorem~6.2 in~\cite{HS} gives a real-analytic family of closed Jordan domains $K_\tau$ for $\tau$ on both sides of $1$, with the asserted common extension. Indeed, in the fixed coordinate $1/\phi$ we pull back $2\Delta Q\,\dA$ to a collar of $\mathbb T$ and extend the density smoothly and positively to the disk. The only term in equation~(6.14) in~\cite{HS} involving interior values vanishes for a time-independent density. The Herglotz integral and its continuation use only the positive real-analytic density in the collar.

Let $g_s$ be the Green function of $\C\setminus K_s$ with pole at infinity, extended by zero on $K_s$, and let $\omega_s$ be harmonic measure at infinity. With the normalization of equation~(2.5) in~\cite{HW}, the flow gives the following identity in the sense of distributions
\[
 \frac{\diff}{\diff s}\bigl(\mathbf{1}_{K_s}\,2\Delta Q\,\dA\bigr)
 =\diff\omega_s=2\Delta g_s\,\dA.
\]
The outward normal velocity of $\partial K_s$ is $\partial_{\mathbf n}g_s/(4\Delta Q)>0$, where $\mathbf n$ is the outward unit normal to $K_s$. Thus $K_s\subset\operatorname{int}K_t$ for $s<t$.
Since $\Delta\check Q_1=\mathbf{1}_{K_1}\Delta Q$ by Subsection~1.2 in~\cite{SoftRH}, we obtain
\[
 u_\tau:=\check Q_1+\int_1^\tau g_s\,\diff s,\qquad
 \Delta u_\tau=\mathbf{1}_{K_\tau}\Delta Q.
\]
In the interior of $K_\tau$, $u_\tau-Q$ is harmonic and vanishes on the common interior of the $K_s$, where all $g_s$ vanish and $\check Q_1=Q$. By unique continuation and continuity up to the boundary, $u_\tau=Q$ on $K_\tau$. Moreover, $\Delta u_\tau$ is nonnegative with support $K_\tau$, since this holds at $\tau=1$ and $\Delta Q>0$ in the collar swept out by the curves.

For $z\in\partial K_t$ with $t>\tau$, strict nesting gives
\[
 Q(z)-u_\tau(z)=\int_\tau^t g_s(z)\,\diff s>0.
\]
For $\tau$ close enough to $1$, this gives $u_\tau<Q$ in a uniform exterior collar. Farther out, the strict inequality persists on compact sets by continuity and the absence of exterior contact at $\tau=1$. Near infinity it follows from the growth assumption, since $u_\tau(z)=\tau\log|z|+\Ordo(1)$ uniformly. Thus $u_\tau$ is a subharmonic minorant of $Q$. The difference of any competing minorant and $u_\tau$ is subharmonic in the exterior, bounded above at infinity and nonpositive on $\partial K_\tau$. The maximum principle gives $u_\tau=\check Q_\tau$, whence $K_\tau=\mathscr S_\tau$.
\end{proof}
On a slightly smaller closed exterior disk, the derivatives of the inverse maps and their reciprocals are uniformly bounded, including at infinity, by compactness and conformality.

Put $\tau:=n/m$ and suppose that $\tau\in I$. Replacing $m$ by $n$ and $Q$ by $Q/\tau$ in the preceding construction leaves the weight unchanged, since $\e^{-2nQ/\tau}=\e^{-2mQ}$. The corresponding obstacle solution is $\check Q_\tau/\tau$, with interior harmonic continuation $\breve Q_\tau/\tau$. Write $R_\tau:=Q-\breve Q_\tau$. In terms of disk coordinates, we put
\[
 \mathrm{R}_\tau:=\tau^{-1}(R_\tau\circ\phi_\tau^{-1}).
\]
The boundary values of $Q\circ\phi_\tau^{-1}$ extend to a common complex annulus, with uniform bounds, by real analyticity of $Q$ on a fixed neighborhood of $\Gamma_1$ and the common conformal collar. Laurent decomposition constructs the harmonic continuation with uniform bounds on a smaller annulus. The obstacle matching of values and first derivatives gives
\[
 \mathrm{R}_\tau(z)=(|z|^2-1)^2 J_\tau(z),\qquad J_\tau|_{\mathbb T}>0.
\]
Indeed, in polarized coordinates the two vanishing conditions give divisibility by $(z\bar w-1)^2$, and strict subharmonicity gives positivity of the remaining factor on the real circle. The quotient is uniformly bounded on a smaller neighborhood by Cauchy estimates in the transverse coordinate. The boundary values of $J_\tau$ have a common positive lower bound, since $\Delta Q$ and $|(\phi_\tau^{-1})'|$ do. By shrinking the neighborhood once more, $J_\tau$ has positive real part there, uniformly. Thus $\widehat{\mathrm{R}}_\tau=(|z|^2-1)\sqrt{J_\tau}$ and its derivatives have common analytic bounds, and $\bar\partial\widehat{\mathrm{R}}_\tau$ stays away from zero near the circle. The exterior factor $\mathrm{H}_{\mathrm{R}_\tau}$ is obtained by exponentiating the exterior holomorphic extension of its real logarithmic boundary modulus. The latter has a common analytic annulus and uniform bounds, since the positive boundary factor is uniformly separated from zero. Laurent projection and exponentiation give common bounds for $\mathrm{H}_{\mathrm{R}_\tau}$ and its reciprocal. The formulas for $W_{\mathrm{R}_\tau}$ and $\mathrm{B}_{0,\tau}$ from Section~3 and Subsection~5.2 in~\cite{SoftRH} give uniform bounds for their polarizations. We use the projection estimates and, after subtracting the boundary value, Lemma~\ref{division} to divide by the transverse factor. Since $(1-|z|^2)/\widehat{\mathrm{R}}_\tau=-1/\sqrt{J_\tau}$, the three multipliers in~\eqref{operators} also have uniformly bounded polarizations on a common cell. Lemma~\ref{containment} thus permits a common choice of $\sigma_\pm$ in Subsection~\ref{remainders}, with $m$ replaced by $n$.

\subsection{Uniform global estimates}
Fix the radial cutoffs from Section~4 in~\cite{SoftRH} inside the common disk collar. The physical cutoffs are their compositions with $\phi_\tau$, extended by zero where necessary. Their derivatives are uniformly bounded and supported in an inner collar of $\mathscr S_\tau$ on which $\Delta(Q/\tau)$ is uniformly positive. The preceding factorization gives a uniform positive lower bound for $\mathrm{R}_\tau$ on the fixed transition annuli and $\mathrm{R}_\tau\asymp (|z|-1)^2$ near the circle, uniformly in $\tau$. On compact subsets of the exterior away from the collar, the proof of Lemma~\ref{evolution} gives a common positive lower bound for the obstacle gap. Shrinking $\epsilon$ if necessary, we may assume that
\[
 1+\epsilon<\liminf_{|z|\to\infty}\frac{Q(z)}{\log|z|},
 \qquad\text{whence}\qquad
 \mathrm{R}_\tau(z)\geq a\log|z|-b\quad (|z|\to\infty),
\]
with $a>0$ and $b$ independent of $\tau$. Splitting at a large fixed radius and integrating the power bound gives uniform exponential decay of the tail integrals in (4.2.11).

The common bounds on $\mathrm{R}_\tau$, its derivatives, the cutoffs and the reconstructed functions give uniform estimates for the Gaussian collar integrals and boundary terms in (4.2.5)--(4.2.9). For example, the quadratic estimate and $|\bar\partial\mathrm{R}_\tau|=\Ordo(\bigl||z|-1\bigr|)$ give
\[
 \int_{\text{collar}}\e^{-n\mathrm{R}_\tau}|\bar\partial \mathrm{R}_\tau|\,\mathrm dA=\Ordo(n^{-1}).
\]

Proposition~2.1 in~\cite{SoftRH} holds uniformly. The local weighted mean-value estimate on disks of radius $n^{-1/2}$ uses a common bound for $\Delta(Q/\tau)$ on the boundary collar, and the exterior maximum principle extends the resulting boundary estimate with the obstacle exponent. For functions defined only outside a compact inner core, the same local estimate applies on the smaller inward collar. See also the proof of Proposition~2.2.2 in~\cite{HW}. For $Q/\tau$, Proposition~2.2 in~\cite{SoftRH} gives the constant $1/(2n)$ in the squared-norm estimate. The denominator $\Delta(Q/\tau)$ is uniformly positive on the support of the cutoff derivative. Thus the estimates (4.3.1), (4.3.8), (4.3.9) and (4.4.2)--(4.4.4) in~\cite{SoftRH} hold uniformly without global strict subharmonicity. In comparing leading coefficients we use the uniform bounds on $\phi_\tau'(\infty)$ and retain the potentially large factor
\[
 c_{m,n}:=\bigl(\phi_\tau'(\infty)\bigr)^{-n-1}\e^{-m\mathscr{Q}_\tau(\infty)}.
\]

Recall that $Q$ is $1$-admissible in the sense of Subsection~\ref{assumptions} and that $I=[1-\epsilon,1+\epsilon]$.

\begin{thm}\label{uniformtau}
Under the assumptions of Subsection~\ref{assumptions}, there exist $\epsilon,\delta>0$ and $r_*<1$ such that, for $n/m\in I$ and $m$ sufficiently large, the soft Riemann--Hilbert approximation with truncation index proportional to $n$ satisfies
\[
 \|P_{m,n}-\chi_\tau P^{\approx}_{m,n}\|_{mQ}
 =\Ordo(c_{m,n}\e^{-\delta m}),
 \qquad \|P_{m,n}\|_{mQ}\asymp c_{m,n}m^{-1/4},
\]
where $P_{m,n}$ is monic. On $|\phi_\tau|>r_*$ we have
\[
 P_{m,n}=c_{m,n}\phi_\tau^n \e^{m\mathscr{Q}_\tau}\phi_\tau'
 \big(\mathrm{F}^{\approx}_{m,n}\circ\phi_\tau+\Ordo(\e^{-\delta m})\big).
\]
All constants are independent of $\tau$. The zeros are separated from $\Gamma_\tau$ by a common positive distance.
\end{thm}
\begin{proof}
The uniform residual and the preceding global bounds give the weighted estimate as in Section~4, since $n\asymp m$. For the relative estimate the inward obstacle gap is bounded by $C(1-|\phi_\tau|)^2$ with common $C$. Choose $r_*$ close enough to one that this gap consumes less than half the exponential gain. The uniform nonvanishing of the leading exterior factor gives the zero-free collar. The common conformal bounds convert its width to a uniform Euclidean distance. The Gevrey remainder estimate follows by adding the tail estimate of Section~3 to the exponential error. Indeed, for $1\leq k\leq\alpha m$ with $\alpha>0$ sufficiently small, $k!\geq(k/\e)^k$ gives
\[
 D^k k!m^{-k}\geq \e^{-\alpha m\log(\e/(D\alpha))},
\]
so the exponential error is absorbed.
\end{proof}

\end{document}